\documentclass[11pt]{amsart}
\usepackage[utf8]{inputenc}
\usepackage{amsmath,amssymb,amsthm}
\usepackage{hyperref}

\newtheorem{theorem}{Theorem}[section]
\newtheorem{lemma}[theorem]{Lemma}

\theoremstyle{remark}
\newtheorem{remark}[theorem]{Remark}
\theoremstyle{definition}
\newtheorem{problem}[theorem]{Problem}

\newcommand{\R}{\mathbb{R}}

\title[Huijsmans' problem for algebras of type 2]{An answer to Huijsmans' problem for normed lattice-ordered algebras of type 2}
\author{Ay\c{s}e Uyar}
\address{Retired Professor of Mathematics, Istanbul, Turkey}
\email{ayseuyar70@gmail.com, ayseu@gazi.edu.tr}
\date{}

\begin{document}

\begin{abstract}
Huijsmans asked whether a unital Banach lattice algebra
in which every nonzero positive element is invertible
is necessarily lattice and algebra isomorphic to
$\mathbb{R}$.
Scheffold gave an affirmative answer for Banach lattice
algebras of type~$1$.
In this paper, we establish an affirmative answer for
normed lattice-ordered algebras of type~$2$.
Since every lattice-ordered algebra of type~$n$ is
also of type~$n+1$, our result extends Scheffold's
theorem in two directions: it covers a wider class
of lattice-ordered algebras and removes the
completeness assumption.

\end{abstract}

\maketitle

\section{Introduction}

A \emph{normed lattice-ordered algebra} is a real associative lattice-ordered algebra $A$ equipped with a lattice norm satisfying $\|xy\|\le\|x\|\|y\|$ for all $x,y\in A$. Thus $xy\ge0$ whenever $x,y\ge0$. If the norm is complete, $A$ is a Banach lattice algebra. Throughout, \emph{unital} means that $A$ has a unit $e>0$. For unexplained terminology and notation concerning
Riesz spaces and Banach lattices, we refer to
\cite{AB,LZ,Sch74}. 

\begin{problem}[Huijsmans]\label{prob:H}
Let $A$ be a unital Banach lattice algebra such that every $a>0$ is invertible. Is $A$ isomorphic to $\R$?
\end{problem}

Huijsmans \cite{Huijsmans} proved that an Archimedean
lattice-ordered algebra with a positive unit is isomorphic
to $\R$ both as a lattice and as an algebra if every
nonzero positive element has a positive inverse.
Ercan and \"Onal \cite{EO} constructed an infinite-dimensional
Archimedean lattice-ordered division algebra, namely the
field $\R((x))$ of formal Laurent series with the
coefficientwise order. Their example gives a negative
answer in the absence of a norm, even under the stronger
assumption that every nonzero element is invertible.
However, since every real normed division algebra is
finite-dimensional by the Frobenius--Gelfand--Mazur
theorem (see \cite[Section~14]{BD}), their example admits
no algebra norm. Thus, it does not provide a
counterexample in the setting of normed lattice-ordered
algebras.

For Banach lattice algebras, the question is recorded
in \cite[Open Question~10]{Em}. Scheffold
\cite[Corollary~2]{Sche03} established an affirmative
answer in the finite-dimensional case.
To the best of our knowledge, the problem remains
open in the general case.

Motivated by Bonsall's notion of type $n$ semi-algebras \cite{Bon60}, type $n$ lattice-ordered algebras were introduced in \cite[Definition~2.1]{Uyar}. A lattice-ordered algebra with unit $e>0$ is of \emph{type $n$}, where $n$ is a nonnegative integer, if $(e+a)^{-1}$ exists and
\[
a^n(e+a)^{-1}\ge0\qquad(a\ge0),
\]
where $a^0=e$. Since $a^{n+1}(e+a)^{-1}=a\bigl(a^n(e+a)^{-1}\bigr)$, type $n$ implies type $n+1$.
Scheffold \cite[Theorem~6]{Sche03} settled the type~$1$ Banach lattice algebra case. An affirmative answer for lattice-ordered algebras of type~$0$ was obtained in \cite[Theorem~5.1]{Uyar}. Recall that a unital lattice-ordered algebra $A$ is
called a \emph{$u$-algebra} if, for every positive
invertible element $x\in A$, the inverse $x^{-1}$
belongs to the pseudo uniform closure of the
subalgebra generated by $x$ and $e$
(see \cite[Definition~5.2]{Uyar}). Moreover, \cite[Theorem~5.6]{Uyar} extends the type~$1$ result to lattice-ordered algebras satisfying the $u$-algebra property. Every unital Banach lattice algebra of type $n$ is a $u$-algebra \cite[Example~5.3]{Uyar}. Our main result is the following.

\begin{theorem}\label{thm:main}
Let $A$ be a unital normed lattice-ordered algebra in which every nonzero positive element is invertible. If $A$ is of type~$2$, then $A=\R e$.
\end{theorem}

In particular, this recovers the results for types~$0$ and~$1$ in the Banach case. The proof uses the atomicity of the unit and the decay of the inverses $(e+Nw)^{-1}$ for positive elements $w$ disjoint from the unit.

\section{The unit is an atom}

\begin{lemma}\label{lem:atom}
Let $A$ be an Archimedean lattice-ordered algebra
with unit $e>0$ in which every $a>0$ is invertible. Then:
\begin{enumerate}
\item[(i)] the order ideal $I_e$ generated by $e$ equals $\R e$, so $e$ is an atom;
\item[(ii)] $A=\R e\oplus D$ with $D=\{e\}^d$.
\end{enumerate}
\end{lemma}
\begin{proof}
(i) Let $u,v\in I_e$ with $u,v\ge0$ and $u\wedge v=0$, say $u\le\lambda e$ and $v\le\mu e$. Then $uv\le u(\mu e)=\mu u$ and $uv\le(\lambda e)v=\lambda v$, so $0\le uv\le\mu u\wedge\lambda v=0$. If $u>0$, then $u$ is invertible and $v=u^{-1}(uv)=0$. Hence $I_e$ contains no pair of disjoint nonzero positive elements. For $x\in I_e$ we have $x^+\wedge x^-=0$, so $x^+=0$ or $x^-=0$; thus $I_e$ is totally ordered. Being also Archimedean, $I_e$ is isomorphic to $\R$ \cite[Ch.~II, Prop.~3.4]{Sch74}, and since $0\ne e\in I_e$ we get $I_e=\R e$.

(ii) By (i), $\R e$ is a minimal ideal of the Archimedean space $A$, hence a projection band \cite[Ch.~II, Prop.~3.5]{Sch74}; see also \cite[Thm.~26.4]{LZ}. Therefore $A=\R e\oplus(\R e)^d=\R e\oplus D$.

\end{proof}

\begin{remark}
Under the same invertibility assumption, the identity $I_e=\R e$ for Banach lattice algebras was established in \cite[Corollary~2.3]{Uyar05}. Lemma~\ref{lem:atom} shows that neither a norm nor uniform completeness is needed for this conclusion.
\end{remark}

\section{Proof of Theorem~\ref{thm:main}}
\begin{proof}[Proof of Theorem~\ref{thm:main}]
Suppose that $A\ne\R e$. By Lemma~\ref{lem:atom}, choose $0<w\in D$. For each $N\in\mathbb{N}$, the type~$2$ assumption yields
\[
\begin{aligned}
0 &\leq (Nw)^2(e+Nw)^{-1}\\
  &= \bigl((Nw-e)(e+Nw)+e\bigr)(e+Nw)^{-1}\\
  &= Nw-e+(e+Nw)^{-1}.
\end{aligned}
\]
Consequently, $e\le Nw+|(e+Nw)^{-1}|$. Since $e\wedge Nw=0$, we obtain
\[
\begin{aligned}
e&=e\wedge\bigl(Nw+|(e+Nw)^{-1}|\bigr)\\
 &\le (e\wedge Nw)+(e\wedge|(e+Nw)^{-1}|)\\
 &\le |(e+Nw)^{-1}|.
\end{aligned}
\]
By monotonicity of the norm,
\[
0<\|e\|\le\|(e+Nw)^{-1}\|.
\]
On the other hand, put $b_N=(e+Nw)^{-1}$. Since $w$ is invertible, the identity $(e+Nw)b_N=e$ gives
\[
Nb_N=w^{-1}-w^{-1}b_N.
\]
Taking norms, we obtain
\[
N\|b_N\|
\leq \|w^{-1}\|+\|w^{-1}\|\|b_N\|,
\]
and hence
\[
(N-\|w^{-1}\|)\|b_N\|\leq\|w^{-1}\|.
\]
For $N>\|w^{-1}\|$, it follows that
\[
\|b_N\|\le\frac{\|w^{-1}\|}{N-\|w^{-1}\|}\longrightarrow0,
\]
a contradiction. Therefore $A=\R e$.
\end{proof}

\begin{remark}
Let $A$ be a unital normed lattice-ordered algebra
in which every nonzero positive element is invertible,
and suppose that $A\ne\R e$.
Let $P$ be the band projection onto $\R e$ and define
the lattice homomorphism $t:A\to\R$ by $P(x)=t(x)e$.
Then $t(e)=1$, $\ker t=D$, and
$|t(x)|\|e\|\leq\|x\|$ for every $x\in A$.
Hence $t$ is continuous.

For $0<w\in D$ and $\lambda>0$, put
$q_\lambda=t((e+\lambda w)^{-1})$.
As in the proof of Theorem~\ref{thm:main}, we have
$q_\lambda\to0$ as $\lambda\to\infty$.
For $n\geq2$, polynomial division gives
\[
a^n(e+a)^{-1}
=
\sum_{k=0}^{n-1}(-1)^{n-1-k}a^k
+(-1)^n(e+a)^{-1}.
\]
Taking $a=\lambda w$ and applying $t$, we see that
the type~$n$ condition implies
\[
q_\lambda\geq1
\]
for $n=2$, and
\[
(-1)^n\left[
q_\lambda-1+
\sum_{k=2}^{n-1}(-1)^{k+1}\lambda^k t(w^k)
\right]\geq0
\]
for $n\geq3$.

\begin{enumerate}
\item[(i)]
For $n=2$, this contradicts $q_\lambda\to0$ as
$\lambda\to\infty$ and provides an alternative
proof of Theorem~\ref{thm:main}.

\item[(ii)]
For $n=4$, we obtain
\[
q_\lambda\geq
1+\lambda^2t(w^2)-\lambda^3t(w^3).
\]
Since $t(w^2)\geq0$ and $q_\lambda\to0$,
it follows that $t(w^3)>0$.
Thus, if $A$ is of type~$4$ and $A\ne\R e$,
then every nonzero positive element $w$ disjoint
from $e$ satisfies
\[
w^3\wedge e>0.
\]
Since every lattice-ordered algebra of type~$3$
is also of type~$4$, this necessary condition
also holds for type~$3$ algebras.
\end{enumerate}
\end{remark}

\end{document}